\documentclass[11pt,a4paper,reqno]{amsart}
\usepackage[paper=a4paper,textwidth=146mm,textheight=229mm,centering,
headheight=14pt,headsep=15pt,footskip=25pt]{geometry}
\usepackage{amsmath,amssymb,amsthm}
\usepackage{tikz}
\usepackage[unicode,hidelinks,bookmarksnumbered=true]{hyperref}
\hypersetup{pdftitle={A proof of Shub's growth rate conjecture on the two-sphere},
pdfauthor={Adrian Myszkowski},
pdfsubject={Periodic points of differentiable self-maps of the two-sphere},
pdfkeywords={Periodic points, growth rate inequality, Lefschetz number, fixed point index, Levine\textendash{}Tristram signature, configurations of surfaces}}
\newtheorem{theorem}{Theorem}[section]
\newtheorem{proposition}[theorem]{Proposition}
\newtheorem{lemma}[theorem]{Lemma}
\newtheorem{corollary}[theorem]{Corollary}
\newtheorem*{mainthm}{Theorem A}
\theoremstyle{definition}
\newtheorem{definition}[theorem]{Definition}
\newtheorem{example}[theorem]{Example}
\theoremstyle{remark}
\newtheorem{remark}[theorem]{Remark}
\numberwithin{equation}{section}
\DeclareMathOperator{\Fix}{Fix}
\DeclareMathOperator{\ind}{ind}
\DeclareMathOperator{\sgn}{sgn}
\DeclareMathOperator{\lk}{lk}
\newcommand{\Z}{\mathbb Z}
\newcommand{\Q}{\mathbb Q}
\newcommand{\R}{\mathbb R}
\newcommand{\C}{\mathbb C}
\newcommand{\id}{\mathrm{id}}
\newcommand{\doilink}[1]{\href{https://doi.org/#1}{\textup{doi:\,#1}}}
\newcommand{\arxivlink}[1]{\href{https://arxiv.org/abs/#1}{\textup{arXiv:\,#1}}}
\begin{document}
\title[Shub's growth rate conjecture on the two-sphere]{A proof of Shub's growth rate conjecture\\
on the two-sphere}
\author{Adrian Myszkowski}

\begin{abstract}
We prove Shub's growth rate conjecture for every $C^1$ self-map
$f$ of the two-sphere. Let $P_n(f)$ denote the number of fixed
points of $f^n$. For $D=|\deg f|\ge 2$ we obtain
$\liminf_{n\to\infty} P_n(f)/D^n\ge 1/8$.
We write $f^n$ as a composition of two iterates and count
intersections of their graphs in $S^2\times S^2$. For the link
$K$ of each isolated intersection we show that the
Levine--Tristram signatures satisfy
$|2\sigma_t(K)-\sigma_{2t}(K)|\le 1$ for rational $0<t<1/4$.
Applying Gilmer's inequality for configurations of surfaces at
a suitable pair $t,2t$ then gives a lower bound for the number
of distinct intersections.
\end{abstract}
\maketitle
\markboth{Adrian Myszkowski}{Shub's growth rate conjecture on the two-sphere}

\section{Introduction}

Let $f\colon S^2\to S^2$ be a continuous map of degree $d$. By $P_n(f)$
we denote the number of fixed points of $f^n$. Thus a point of minimal
period $r$ is counted whenever $r$ divides $n$. We put
$P_n(f)=+\infty$ if $\Fix(f^n)$ is infinite and use the convention
$\log 0=-\infty$.

One of the classical problems in the theory of periodic points is to
estimate $P_n(f)$ by means of the Lefschetz numbers $L(f^n)$.
In 1974 M.~Shub and D.~Sullivan \cite[p.~189]{SS} proved that a $C^1$
self-map of a compact manifold has infinitely many periodic points if
the sequence of the Lefschetz numbers of its iterates is unbounded.
They asked whether for smooth maps
\begin{equation}\label{eq:gri}
\limsup_{n\to\infty}\frac{\log P_n(f)}{n}\ \ge\
\limsup_{n\to\infty}\frac{\log |L(f^n)|}{n}.
\end{equation}
M.~Shub \cite[pp.~396--397]{Sh78} formulated this question for $C^1$
maps, viewing fixed points as intersections of the graph of an iterate
with the diagonal. Inequality~\eqref{eq:gri} is known as the growth
rate inequality. It does not hold for all continuous maps. The map
$re^{i\theta}\mapsto 2re^{2i\theta}$ of the Riemann sphere has degree
two, while its only periodic points are $0$ and $\infty$
\cite[p.~189]{SS}.

On the two-sphere the Lefschetz number of $f^n$ is $1+d^n$.
When $\Fix(f^n)$ is finite, the Lefschetz--Hopf formula
\cite[Theorem~2.4.1]{JM} gives
\[
1+d^n=\sum_{p\in\Fix(f^n)}\ind(f^n,p).
\]
The difficulty is that a single summand can be arbitrarily large.
For instance, for each integer $m\ge2$ the polynomial $g_m(z)=z-z^m$
has only two fixed points on the Riemann sphere, namely $0$ and
$\infty$. Since $z-g_m(z)=z^m$, the index at $0$ is $m$, so
$L(g_m)=1+m$ while $P_1(g_m)=2$. In this example the map varies with
$m$. For a fixed $C^1$ map $f$, Shub and Sullivan \cite[p.~189]{SS}
showed that the sequence $\ind(f^n,p)$ is bounded if $p$ is an
isolated fixed point of every iterate. However, their bound depends
on $p$ and gives no control over the indices at points of different
periodic orbits.

The known results concern maps with an additional structure. For maps
preserving a foliation one can sometimes count fixed points by first
finding invariant leaves. C.~Pugh and M.~Shub \cite{PS} obtained
$P_n(f)\ge2^n$ for $C^1$ maps of degree two preserving latitudes.
G.~Graff, M.~Misiurewicz and P.~Nowak-Przygodzki studied latitudinal
maps of $S^m$ \cite[Theorem~5.3]{GMN16}, longitudinal maps of $S^2$
\cite[Theorem~3.5]{GMN18} and maps preserving monopole foliations
\cite[Corollary~2.21 and Theorem~3.5]{GMN19}.
Recently L.~Hern\'andez-Corbato, A.~Moreno-Becerra and
J.~J.~S\'anchez-Gabites \cite[Theorem~3]{HMS} treated $C^1$ maps of
closed surfaces preserving a singular foliation. For a survey we refer
the reader to J.~Xavier \cite[Sections~2--4]{Xa}.

In this paper we prove the growth rate inequality for all $C^1$
self-maps of the two-sphere. Our main result is the following.

\begin{mainthm}
Let $f\colon S^2\to S^2$ be a map of class $C^1$ and degree $d$.
Then
\[
\limsup_{n\to\infty}\frac{\log P_n(f)}{n}\ \ge\
\limsup_{n\to\infty}\frac{\log |L(f^n)|}{n}
=\log\max\{1,|d|\}.
\]
More precisely, if $D=|d|\ge2$, $q\ge5$ is a prime not dividing
$d$, and $k=q-1$, then for every multiple $n$ of $k$
with $n\ge2k$ we have
\[
P_n(f)\ \ge\ \frac{2}{q^2}(D^k-1)(D^{\,n-k}-1).
\]
\end{mainthm}

For $D\ge2$ we also obtain an estimate for all large iterates, namely
\[
\liminf_{n\to\infty}\frac{P_n(f)}{D^n}\ge\frac18
\]
(Theorem~\ref{th:all}). Moreover, if the sets $\Fix(f^n)$ are finite,
it is enough to count the fixed points of nonzero index
(Corollary~\ref{cor:index}). The map $z\mapsto z^d$, for which
$P_n=D^n+1$, shows that the constant $1/8$ cannot be replaced by
a number greater than one. We do not know its optimal value.

\subsection*{Idea of the proof}
In $S^2\times S^2$ the graph of $f^n$ and the diagonal represent
the classes $(1,d^n)$ and $(1,1)$, and their difference has
self-intersection number zero. For this reason we split $f^n$ at
some $1\le k<n$ and write the fixed point equation as
\[
y=f^{\,n-k}(x),\qquad x=f^k(y).
\]
Each equation defines an embedded sphere, even if the corresponding
iterate has critical points, and the projection onto the first factor
identifies their intersection with $\Fix(f^n)$. We orient the two
graphs by $x$ and $y$, respectively. The difference of their homology
classes and its square are
\[
Z=(1-d^k,d^{\,n-k}-1),\qquad
Z\cdot Z=2(1-d^k)(d^{\,n-k}-1).
\]
For $D\ge2$ and fixed $k$, the absolute value of this square
grows like $D^n$. Moreover, for $q,k,n$ as in Theorem~A both
coordinates of $Z$ are divisible by $q$, by Fermat's little theorem.

Suppose that the two spheres have $c<\infty$ common points, and
reverse the orientation of the second graph so that the sum of the
classes is $Z$. In the boundary of a small four-ball about each
common point the graphs cut out an oriented link $K_j$.
An inequality of P.~Gilmer \cite{Gi} gives
\[
c\ge\left|2t(1-t)\,Z\cdot Z+\sum_{j=1}^c\sigma_t(K_j)\right|
\qquad (t=a/q,\ a=1,\ldots,q-1),
\]
where $\sigma_t$ denotes the Levine--Tristram signature. The first
term is of order $D^n$. However, a single link can contribute a large
signature. For the torus link $T(2,2m)$, for instance, $\sigma_t$
differs from $-4mt$ by at most one for rational $0<t<1/2$. Notice
that this leading term is linear in $t$. Hence it cancels if we take
twice the value at $x$ and subtract the value at $2x$. We prove that
\begin{equation}\label{eq:idea}
|2\sigma_x(K)-\sigma_{2x}(K)|\le1
\qquad (x\in\Q,\ 0<x<1/4)
\end{equation}
for every link $K$ which arises in this way, independently of the
fixed point index. On the other hand, the coefficient of $Z\cdot Z$
in the same combination is $4x^2$. Applying Gilmer's inequality at
$t=x$ and at $t=2x$ with $x=1/q$, we therefore get
$4x^2|Z\cdot Z|\le 2c+c+c=4c$, which is the estimate of Theorem~A.

For arbitrary $n>k$ the second coordinate of $Z$ need not be
divisible by $q$. We correct it by adding at most $q-1$ spheres
$\{a\}\times S^2$, which leads to Theorem~\ref{th:all}.

The paper is organized as follows. In Section~\ref{sec:prelim} we
recall the necessary facts on degrees, signatures of links and
Gilmer's inequality. In Section~\ref{sec:contacts} we describe the
links of the intersections and prove the main estimate for their
number. Theorem~A is proved in Section~\ref{sec:proof}.
Section~\ref{sec:all} contains the estimate for all large iterates
and its version for fixed points of nonzero index.

\section{Preliminaries}\label{sec:prelim}

\subsection{Degrees and intersections}
The degree of a continuous map $g\colon S^2\to S^2$ is the integer
defined by $g_*[S^2]=(\deg g)[S^2]$ in $H_2(S^2;\Z)$.
The Lefschetz number of $g$ is
\[
L(g)=\sum_{j=0}^2(-1)^j\operatorname{tr}
(g_{*j}\colon H_j(S^2;\Q)\to H_j(S^2;\Q)).
\]
We use the following facts \cite[pp.~134--136]{Ha},
\cite[Theorems~2.4.1 and~2.4.3]{JM}.

\begin{theorem}\label{th:lf}
The degree is multiplicative under composition. For a self-map
$g$ of $S^2$, $L(g)=1+\deg g$. If $L(g)\ne0$, then
$\Fix(g)\ne\varnothing$.
\end{theorem}

Put $X=S^2\times S^2$ with the product orientation. In the basis
$[S^2\times\{*\}],[\{*\}\times S^2]$ of $H_2(X;\Z)$ the two
coordinates of an oriented surface are the degrees of its projections.
The intersection form and the square of a class are given by
\[
(a,b)\cdot(c,e)=ae+bc,\qquad (a,b)^2=2ab.
\]
This form has signature zero. Over any field the Betti numbers of
$X$ in degrees one and two are $0$ and $2$, respectively.

\subsection{Links and their signatures}
By an oriented link in $S^3$ we mean a finite disjoint union of
oriented smoothly embedded circles. A \emph{Seifert surface} of a
link $K$ is a compact connected oriented embedded surface in $S^3$
whose oriented boundary is $K$. Recall that the linking number of
two disjoint oriented curves is the algebraic intersection number
of the second curve with a surface bounded by the first one.

\begin{definition}\label{def:signature}
Let $V$ be a Seifert matrix of $K$, i.e., the matrix of the form
$(u,v)\mapsto\lk(u^+,v)$ on the first homology of a Seifert surface.
Here $u^+$ is obtained by pushing $u$ off the surface in the positive
normal direction. Put $\omega=\exp(2\pi i t)$, $0<t<1$. The
\emph{signature} $\sigma_t(K)$ and the \emph{nullity} $\eta_t(K)$
are the signature and the nullity of the Hermitian matrix
\[
(1-\omega)V+(1-\bar\omega)V^{\mathsf T}.
\]
\end{definition}

The signature is the number of positive eigenvalues minus the number
of negative ones, counted with multiplicities. Zero eigenvalues
contribute only to the nullity, which is the dimension of the kernel.
We follow the conventions of Gilmer \cite[pp.~363--364, 367]{Gi}.
At a singular value of $t$ we use the signature of the matrix
itself. Mirroring the link changes the sign of the signature.
Reversing all component orientations preserves it.

For a positive integer $m$, let $T(2,2m)$ denote the oriented torus
link obtained by closing a two-strand braid with $m$ positive full
twists, both strands oriented in the direction of the braid.

\begin{proposition}[{\cite[Proposition~5.1, p.~374]{Gi}}]\label{prop:torus}
For $m\ge1$ and a rational number $0<t<1/2$,
\[
\sigma_t(T(2,2m))
=\sum_{j=1}^{2m-1}\sgn\left(m-2mt-j\right),
\qquad \sgn(0)=0 .
\]
\end{proposition}

In \cite{Gi} the summands are the values of a sign function at the
points $1/2+j/(2m)+t$. On the range in question this function
equals $1$ below one, $-1$ above one and $0$ at one, which
gives the stated formula. For instance, the positive Hopf link
$T(2,2)$ has $\sigma_t=-1$ for all $0<t<1/2$.

\subsection{Gilmer's inequality}

Gilmer describes an isolated intersection by the link on the
boundary of a four-ball around it. Inside the ball the surfaces
are replaced by the cone over this link.

\begin{definition}\label{def:config}
A \emph{configuration of $h$ spheres} in $X$ is constructed as
follows \cite[p.~360]{Gi}. Take disjoint closed four-balls in $X$.
From each sphere delete the interiors of finitely many disjoint
disks. Embed the resulting disjoint union smoothly and properly in
the complement of the ball interiors. In each boundary three-sphere
the boundary curves form a link. Extend the map across the missing
disks by coning each link to the centre of its ball. We call the
configuration connected if its image is connected.
\end{definition}

We orient each boundary three-sphere as the boundary of its ball
and the curves as boundaries of the coned disks. Write $z_i$ for the
image of the fundamental class of the $i$-th sphere in $H_2(X;\Z)$.
For a prime $q$ put
\[
Z=\sum_{i=1}^{h}z_i,\quad Q=Z\cdot Z,\quad
\rho=\dim_{\mathbb F_q}\operatorname{span}
\{\bar z_1,\ldots,\bar z_h\},
\]
where the bar denotes reduction in $H_2(X;\mathbb F_q)$.
The nullity of the configuration over $\mathbb F_q$ is $h-\rho$.
We need the following form of Gilmer's theorem.

\begin{theorem}[Gilmer]\label{th:gilmer}
Let a connected configuration of $h$ spheres in $S^2\times S^2$
have $c$ links $K_1,\ldots,K_c$, each with two components.
Suppose that $Z$ is divisible by the prime $q$ in integral
homology. For an integer $a$ with $0<a<q$, put $t=a/q$ and
\begin{equation}\label{eq:A}
A_t=2t(1-t)Q+\sum_{j=1}^{c}\sigma_t(K_j),\qquad
N_t=\sum_{j=1}^{c}\eta_t(K_j).
\end{equation}
Then
\begin{equation}\label{eq:G}
c\ge |A_t|-2+2(h-1)-N_t+2\max\{0,N_t-h+\rho+1\}.
\end{equation}
\end{theorem}

Let us emphasize that the spheres may meet in an arbitrary way.
Each common point enters the inequality only through the signature
and the nullity of its link.

\begin{proof}[Deduction from Gilmer's theorem]
We specialize \cite[Theorem~4.1, p.~371]{Gi}. The covering order
and the number of surfaces, denoted there by $d$ and $n$, are
$q$ and $h$ here.

\medskip
\noindent\emph{The homology class.}
Give every oriented sphere the coefficient $a$, a unit modulo $q$.
Writing $Z=qZ_0$ and setting $y=aZ_0$ gives the required relation
\[
\sum_{i=1}^h a z_i=qy.
\]
The term in Gilmer's formula involving the intersection form is
$2y\cdot(Z-y)=2t(1-t)Q$. The ambient signature is zero.

\medskip
\noindent\emph{The character on a link.}
Let $K$ be one of the links. A positive meridian links its oriented
component once positively. Let $\chi$ send both positive meridians
to $1\in\Z/q\Z$. Since the two coefficients are equal, the
character on $K$ is $a\chi$. In the cyclic cover defined by
$\chi$ this corresponds to the $a$-th eigenspace
\cite[p.~356]{Gi}. In particular the orientations used to define
the meridians are fixed before we choose $a$.

Write $\lambda$ for the linking number of the two components
and give each component the framing $-\lambda$. The linking matrix
\[
B=\begin{pmatrix}-\lambda&\lambda\\
\lambda&-\lambda\end{pmatrix}
\quad\text{satisfies}\quad
Be=0,\qquad e=(1,1)^{\mathsf T}.
\]
Thus the framing is compatible with both $\chi$ and $a\chi$.
In \cite[Theorem~3.6 and the formulas on p.~367]{Gi}, take one
parallel copy of each component and use $s=a$. The resulting link
is isotopic to $K$. The correction to the signature is zero, since
\[
a(q-a)\,e^{\mathsf T}Be
-(ae)^{\mathsf T}B\big((q-a)e\big)=0.
\]
The correction to the nullity vanishes because the number of
components is unchanged. The two local invariants are therefore
$\sigma_t(K)$ and $\eta_t(K)$ of Definition~\ref{def:signature},
including at singular values of $t$.

\medskip
\noindent\emph{Betti numbers and nullities.}
Each sphere has first Betti number zero. Each link contributes its
number of components minus one, so the left-hand side is $c$.
The second Betti number of $X$ contributes $-2$. The two maxima
in Gilmer's formula coincide because $H_1(X;\mathbb F_q)=0$.
The nullity of the configuration is $h-\rho$, whereas the sum of
the link nullities is $N_t$. Each maximum is therefore
$\max\{0,N_t-(h-\rho)+1\}$, giving~\eqref{eq:G}.
\end{proof}

\section{Counting intersections}\label{sec:contacts}

We call an isolated intersection of two distinct embedded surfaces
a \emph{contact}. We count it once, even when the surfaces are
tangent or the local intersection number is zero.

\begin{lemma}\label{lem:link}
Let finitely many oriented $C^1$ embedded spheres in $X$ have
connected union, finite pairwise intersections and no triple points.
There is a connected configuration of spheres with the same individual
homology classes and one link for each contact. Each link either bounds
an oriented annulus in $S^3$, or is $T(2,2m)$ for some $m\ge1$,
up to reflection and simultaneous reversal of the two orientations.
\end{lemma}

\begin{proof}
We choose one ball around each contact. Smoothing the two surfaces
may produce several intersections inside the ball. We need only
the surfaces outside the ball and the link on its boundary.

\medskip
\noindent\emph{A common projection.}
Fix a contact and take coordinates centred there. We seek a linear map
$P\colon\R^4\to\R^2$ nonsingular on both tangent planes.
For each plane the determinant of the restriction of $P$ is a
polynomial in the entries of $P$. It is not identically zero,
since any isomorphism of the plane onto $\R^2$ extends linearly
to $\R^4$. The product of the two polynomials is therefore
nonzero for some $P$, even if the planes coincide.
Take this $P$ as the first coordinate in a real linear
identification with $\C^2$. By the inverse function theorem the
two surfaces in a sufficiently small product of disks are graphs
\[
w=b_1(z),\qquad w=b_2(z),\qquad
|z|\le R,\quad |b_i(z)|<R' .
\]
Choose the fibre radius $R'$ first, then take $R$ so small that
both graphs are defined on a slightly larger closed base disk and
still satisfy the strict fibre bound. Compactness and embeddedness
allow us to exclude all other sheets from a neighbourhood of the
closed box. Since the contact is isolated, we may also assume that
$b_1(z)\ne b_2(z)$ for $0<|z|\le R$. Round the corners away
from the graphs to obtain a four-ball. Its boundary meets the graphs
transversely along two curves in the solid torus
$\{|z|=R,\ |w|\le R''\}$, where $R''<R'$ is chosen large
enough to contain both curves in its interior.

\medskip
\noindent\emph{Smooth approximation.}
Choose the balls pairwise disjoint. Approximate the individual
embeddings in $C^1$ by smooth embeddings
\cite[Chapter~2, Theorems~1.4 and~2.6]{Hi}.
Outside the ball interiors there are no new intersections for all
sufficiently close approximations. Otherwise a subsequence of new
intersections would converge to an original contact outside the
ball interiors, by compactness.

In the old base parameter the new projection is $z\mapsto z+e(z)$
with $\|e\|_{C^1}$ small. For $|z_0|\le R$ the map
$z\mapsto z_0-e(z)$ is a contraction of the larger closed disk
into itself. Thus the new sheets are still graphs over the entire
smaller disk. Their projections remain nonsingular, and the strict
fibre bound and the separation on the base circle persist.
In particular the winding number of $b_2-b_1$ on this circle
is unchanged, by straight-line homotopy.

Retain only the smooth exterior surfaces and cone the two actual
boundary curves in each ball. The two incident spheres now meet
at its centre, so the union is connected. The approximation was
homotopic to the original embedding. Replacing a disk by the cone
on its boundary changes the corresponding cycle by a cycle in
a ball. It follows that each homology class is unchanged.

\medskip
\noindent\emph{The boundary link.}
Use $b_i$ for the smooth graphs and put
\[
\beta=\tfrac12(b_1+b_2),\qquad \delta=\tfrac12(b_2-b_1)
\qquad (|z|=R).
\]
The two points in a fibre are $\beta-\delta$ and $\beta+\delta$, with $\delta\ne0$.
First move them to $-\delta$ and $\delta$ along the paths
$(1-\tau)\beta\pm\delta$, $0\le\tau\le1$. These paths remain in the
open fibre disk by convexity, since $\pm\delta$ also lie in it.
Next change $|\delta|$ linearly to a small positive constant $r$
while keeping its direction fixed (Figure~\ref{fig:fibre}).
The two points in each fibre remain distinct at all times. Points
in different fibres cannot meet, so these motions give an isotopy
of the whole link.

\begin{figure}[htbp]
\centering
\begin{tikzpicture}[x=1.22cm,y=1.22cm,
                    point/.style={circle,fill=black,inner sep=1.45pt},
                    line cap=round]
  \foreach \a in {0,4,8}{
    \draw[thin] (\a,0) circle[radius=1.16];
    \draw[thin] (\a,-.06)--(\a,.06);
    \draw[thin] (\a-.06,0)--(\a+.06,0);
    \node[below=1pt] at (\a,0) {$0$};
  }
  \draw[semithick] (-.90,.09)--(.54,.65);
  \node[point,label=below:$b_1$] at (-.90,.09) {};
  \node[point] at (.54,.65) {};
  \node at (.68,.36) {$b_2$};
  \draw[fill=white] (-.18,.37) circle[radius=1.55pt];
  \node[above=1pt] at (-.18,.37) {$\beta$};
  \draw[->] (1.38,0)--(2.62,0) node[midway,above] {translate};
  \draw[semithick] (3.28,-.28)--(4.72,.28);
  \node[point,label=below:$-\delta$] at (3.28,-.28) {};
  \node[point,label=above:$\delta$] at (4.72,.28) {};
  \draw[->] (5.38,0)--(6.62,0) node[midway,above] {rescale};
  \draw[thin,dashed] (8,0) circle[radius=.4635];
  \draw[semithick] (7.568,-.168)--(8.432,.168);
  \node[point] at (7.568,-.168) {};
  \node[point] at (8.432,.168) {};
  \node at (7.52,-.65) {$-r\hat\delta$};
  \node at (8.48,.65) {$r\hat\delta$};
\end{tikzpicture}
\caption{A single fibre over the base circle. The two points remain
distinct as their midpoint moves to zero and their distance becomes
$2r$. The unit vector $\hat\delta=\delta/|\delta|$ varies along the circle.}
\label{fig:fibre}
\end{figure}
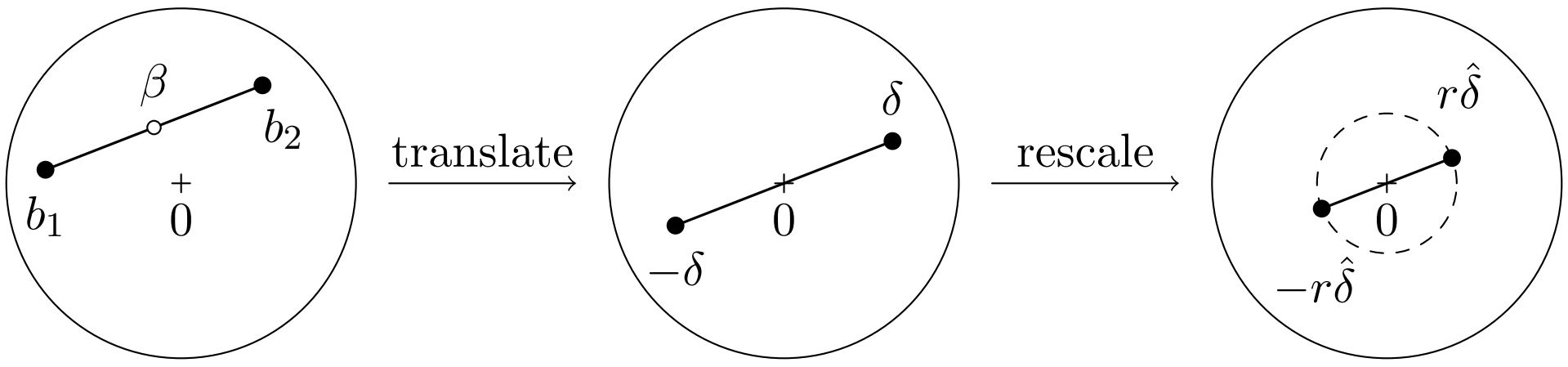

\begin{samepage}
To describe the rotation of the pair over the base circle, lift the
argument of $\delta$ to a function $\alpha$ on $\R$. For some
integer $\ell$ we have
\[
\hat\delta(R e^{i\theta})=e^{i\alpha(\theta)},\qquad
\alpha(\theta+2\pi)=\alpha(\theta)+2\pi\ell .
\]
This integer is the winding number of $b_2-b_1$.
The difference $\alpha(\theta)-\ell\theta$ is periodic, so
contracting it to zero completes the isotopy to
\begin{equation}\label{eq:curves}
z=R e^{i\theta},\qquad w=\pm r e^{i\ell\theta}.
\end{equation}
\end{samepage}
The torus $|z|=R,\ |w|=r$ is the standard unknotted torus in the
boundary of a product of disks. The two curves have the same slope.
If their induced orientations project in opposite directions, they
are the oriented boundary of an annulus on this torus. If they
project in the same direction, each turn of $\delta$ gives one full
twist of a two-strand braid. Its closure is $T(2,2|\ell|)$ for
$\ell\ne0$, up to reflection and simultaneous reversal. For
$\ell=0$ the two curves form an unlink, which bounds an oriented
untwisted annulus.
\end{proof}

Let us emphasize that the winding number $\ell$
in~\eqref{eq:curves} can be arbitrarily large. The following lemma
gives an estimate which does not depend on $\ell$.

\begin{lemma}\label{lem:doubling}
For each of the links $K$ of Lemma~\ref{lem:link} and every rational
$0<x<1/4$ we have
\[
|2\sigma_x(K)-\sigma_{2x}(K)|\le1 .
\]
\end{lemma}

\begin{proof}
If $K$ bounds an oriented annulus, its Seifert matrix has one entry,
say $\nu$. The Hermitian matrix of Definition~\ref{def:signature}
has entry $(2-2\cos(2\pi t))\nu$. Both signatures are equal to
$\sgn\nu$, and the assertion follows.

For $K=T(2,2m)$ we separate the part of the signature that
grows with $m$ from a bounded periodic term. Put
\[
\psi(u)=
\begin{cases}
1-2\{u\},&u\notin\Z,\\
0,&u\in\Z,
\end{cases}
\qquad \{u\}=u-\lfloor u\rfloor.
\]
We claim that for $0<t<1/2$, $t\in\Q$,
\begin{equation}\label{eq:saw}
\sigma_t(K)=-4mt-\psi(2mt).
\end{equation}
Indeed, put $b=m-2mt$ in Proposition~\ref{prop:torus}.
If $b\notin\Z$, precisely $\lfloor b\rfloor$ summands are positive
and the rest are negative. The sum is $2\lfloor b\rfloor-2m+1$.
If $b\in\Z$, the term with $j=b$ vanishes and the sum is $2b-2m$.
This gives~\eqref{eq:saw} in both cases.

The choice $x<1/4$ lets us use~\eqref{eq:saw} at both $x$
and $2x$. The terms linear in $m$ cancel. With $u=2mx$ we get
\[
2\sigma_x(K)-\sigma_{2x}(K)=\psi(2u)-2\psi(u)
=\begin{cases}
-1,&0<\{u\}<1/2,\\
1,&1/2<\{u\}<1,\\
0,&\{u\}=0\text{ or }1/2 .
\end{cases}
\]
Reflection and simultaneous reversal do not change the absolute value.
\end{proof}

\begin{example}
Fix $x=s/q$, where $s,q$ are integers with $0<s<q/4$.
For each integer $j\ge1$, put $K=T(2,2jq)$. Both arguments
of $\psi$ in the calculation above are integers. Thus
\[
\sigma_x(K)=-4js,\qquad \sigma_{2x}(K)=-8js.
\]
Notice that both signatures grow in absolute value with $j$, while
their combination in Lemma~\ref{lem:doubling} is zero. For the Hopf link
$T(2,2)$ both signatures are $-1$, so the bound one is attained.
\end{example}

\begin{proposition}\label{prop:square}
Under the hypotheses of Lemma~\ref{lem:link}, let $c$ be the number of
contacts. Suppose that the sum $Z$ of the oriented classes is divisible
by a prime $q\ge5$ and at least one of the classes is nonzero modulo
$q$. If $s$ is an integer with $0<s<q/4$, then
\[
c\ge (s/q)^2|Z\cdot Z|.
\]
\end{proposition}

\begin{proof}
Use the configuration of Lemma~\ref{lem:link} and put $x=s/q$.
Keep the orientations of all spheres, and hence of all links, fixed.
Apply Theorem~\ref{th:gilmer} first with $a=s$, then with $a=2s$.
For $t=x,2x$, bounding the maximum in~\eqref{eq:G} from below by
$N_t-h+\rho+1$, we obtain
\begin{equation}\label{eq:nullity}
c\ge |A_t|+N_t+2(\rho-1)\ge |A_t|+N_t ,
\end{equation}
since $\rho\ge1$. In particular $|A_t|\le c$. The stronger
inequality~\eqref{eq:nullity} will allow us to discard fixed points
of index zero in Section~\ref{sec:all}.

The coefficient of $Q$ in $2A_x-A_{2x}$ is
\[
2\big(2x(1-x)\big)-2(2x)(1-2x)=4x^2.
\]
The links and their orientations are the same in both applications
of~\eqref{eq:A}. Grouping the signatures by contact gives
\[
4x^2Q=2A_x-A_{2x}
-\sum_{j=1}^c\big(2\sigma_x(K_j)-\sigma_{2x}(K_j)\big).
\]
Lemma~\ref{lem:doubling} bounds the sum in absolute value by $c$.
Consequently
\[
4x^2|Q|\le 2|A_x|+|A_{2x}|+c\le4c.\qedhere
\]
\end{proof}

\section{Proof of the main theorem}\label{sec:proof}

Let $u,v\colon S^2\to S^2$ be of class $C^1$. Consider the two
spheres
\begin{equation}\label{eq:st}
S=\{(x,u(x))\mid x\in S^2\},\qquad
T=\{(v(y),y)\mid y\in S^2\},
\end{equation}
oriented by the parameters $x,y$, respectively. Their intersections
correspond bijectively to the fixed points of $v\circ u$ by the map
$x\mapsto(x,u(x))$. We have
\[
[S]=(1,\deg u),\qquad [T]=(\deg v,1),\qquad
([S]-[T])^2=2(1-\deg v)(\deg u-1).
\]
Reversing the orientation of $T$ makes the sum of the two classes
equal to $[S]-[T]$.

\begin{proof}[Proof of Theorem~A]
Suppose $D=|d|\ge2$ and choose $q,k,n$ as in the statement.
It suffices to consider the case $P_n(f)<+\infty$.
In~\eqref{eq:st} put
\[
v=f^k,\qquad u=f^{\,n-k}.
\]
The two spheres meet, since $L(f^n)=1+d^n\ne0$ by
Theorem~\ref{th:lf}. Their union is therefore connected.
By Fermat's little theorem $d^k\equiv1\pmod q$. As $k\mid n$,
we also have $d^{\,n-k}\equiv1\pmod q$. Thus
\[
Z=[S]-[T]=(1-d^k,d^{\,n-k}-1)
\in qH_2(X;\Z).
\]
The class $[S]$ is nonzero modulo $q$. Since $q$ is odd, both
exponents $k$ and $n-k$ are even, so
$|Z\cdot Z|=2(D^k-1)(D^{\,n-k}-1)$.
Proposition~\ref{prop:square} with $s=1$ gives
\[
P_n(f)\ge \frac{1}{q^2}|Z\cdot Z|
=\frac{2}{q^2}(D^k-1)(D^{\,n-k}-1).
\]
There is always a prime $q\ge5$ not dividing $d$. Fix one
such prime. Along the multiples of $k=q-1$ the bound reads
\[
\frac{P_n(f)}{D^n}\ge
\frac{2}{q^2}(1-D^{-k})(1-D^{-(n-k)}).
\]
The right-hand side tends to $2(1-D^{-k})/q^2>0$. Hence the
upper exponential growth rate of $P_n(f)$ is at least $\log D$,
which is the exponential growth rate of $|1+d^n|$.

If $d=0,1,-1$, the numbers $|1+d^n|$ are bounded by two and
are positive at every even $n$. Theorem~\ref{th:lf} gives
$P_{2j}(f)\ge1$ for every $j\ge1$. This proves the assertion
also in these cases.
\end{proof}

\begin{example}
If $d=2$, we may take $q=5$, $k=4$. For $j\ge2$ we get
\[
P_{4j}(f)\ge\frac65(2^{4j-4}-1)
=\frac{3}{40}\,2^{4j}-\frac65 .
\]
Already this single progression of exponents gives the growth rate
$\log 2$.
\end{example}

\section{A lower bound for all large iterates}\label{sec:all}

Fix $q$ and $k=q-1$ as in Theorem~A. For any $n>k$, the
first coordinate of $Z$ is divisible by $q$. Adding at most
$q-1$ copies of $(0,1)$ makes the second coordinate divisible
by $q$ as well.

Each added sphere $\{a\}\times S^2$ meets the first graph once
and the second in a fibre of $f^k$. Since $k$ stays fixed as
$n$ increases, we can choose these fibres to have the same finite
cardinality for all $n$ with $P_n(f)<+\infty$.

A value $a\in S^2$ is called a \emph{regular value} of a $C^1$
map $v\colon S^2\to S^2$ if $Dv(y)$ is invertible at every
$y\in v^{-1}(a)$. By Sard's theorem in equal dimensions
\cite[p.~883]{Sa} the critical values have measure zero.

\begin{lemma}\label{lem:fibre}
Fix $v\colon S^2\to S^2$ of class $C^1$. There exist a nonempty
open set $U\subset S^2$ and an integer $b\ge0$ with the following
property. For every $u\colon S^2\to S^2$ of class $C^1$ with
$\Fix(v\circ u)$ finite and every integer $r\ge0$ we can choose $r$
distinct points $a_i\in U$ so that adding the spheres
$\{a_i\}\times S^2$ to~\eqref{eq:st} creates precisely $r(1+b)$
new contacts, all transverse, and no triple points.
\end{lemma}

\begin{proof}
Choose a regular value of $v$. Its inverse image is discrete and
compact, hence finite, of cardinality $b$, say. Take disjoint
neighbourhoods of these points on which $v$ is a diffeomorphism
onto an open set. The image of their compact complement misses the
chosen value. Shrinking a neighbourhood $U$ of the value, we see
that every element of $U$ has exactly $b$ preimages, all regular.

Choose distinct $a_i\in U\setminus\Fix(v\circ u)$. Each added
sphere intersects $S$ at $(a_i,u(a_i))$ and $T$ at the $b$
points $(a_i,y)$ with $v(y)=a_i$. These intersections are
transverse because the first projection on $S$ is the identity
in the parameter $x$, and on $T$ it is $v$. No new point lies
on both graphs and the added spheres are mutually disjoint.
\end{proof}

\begin{theorem}\label{th:all}
Let $f\colon S^2\to S^2$ be of class $C^1$ and $D=|\deg f|\ge2$.
Then
\[
\liminf_{n\to\infty}\frac{P_n(f)}{D^n}\ge\frac18 .
\]
\end{theorem}

\begin{proof}
Fix a prime $q\ge5$ not dividing $d=\deg f$. Put
\[
k=q-1,\qquad s=\lfloor q/4\rfloor,\qquad x=s/q .
\]
In particular $0<s<q/4$. Fix $v=f^k$ and take $b=b_k$
from Lemma~\ref{lem:fibre}. For each $n>k$ put $u=f^{n-k}$
and $M=d^{\,n-k}$. Choose the unique integer $r$ such that
\[
0\le r<q,\qquad M-1+r\equiv0\pmod q.
\]
If $P_n(f)$ is finite, add the $r$ spheres of Lemma~\ref{lem:fibre}
to $S,-T$, orienting each by the second factor. The union is
connected, since the two graphs meet and each new sphere meets $S$.
The total class
\[
Z=(1-D^k,M-1+r)
\]
is divisible by $q$. As before $[S]$ is nonzero modulo $q$.
Proposition~\ref{prop:square} yields
\begin{equation}\label{eq:extra}
P_n(f)+r(1+b_k)\ \ge\ 2x^2(D^k-1)|M-1+r|.
\end{equation}
This also holds for $P_n(f)=+\infty$. When $d<0$ and $n$
is odd, $M$ is negative. In either case the reverse triangle
inequality gives $|M-1+r|\ge D^{n-k}-q$. Since $r<q$, we have
\[
\frac{P_n(f)}{D^n}\ge
2x^2(1-D^{-k})-\frac{2qx^2(D^k-1)+q(1+b_k)}{D^n}.
\]
For the chosen prime $q$ the numerator of the last fraction is
independent of $n$. Thus
\[
\liminf_{n\to\infty}\frac{P_n(f)}{D^n}\ge
2\left(\frac{\lfloor q/4\rfloor}{q}\right)^2(1-D^{1-q}).
\]
Letting $q$ tend to infinity through these primes gives the bound~$1/8$.
\end{proof}

\begin{remark}
For each $q$ we let $n$ tend to infinity with $k=q-1$ fixed.
Thus the number of additional intersections is bounded by
$(q-1)(1+b_k)$ throughout this limit. No uniform bound on the
size of a regular fibre of $f^k$ as $k\to\infty$ is needed.
\end{remark}

\subsection{Points with nonzero index}

At an isolated fixed point $x$ of a self-map $g$ of $S^2$,
$\ind(g,x)$ denotes the local degree of $\id-g$ in coordinates
centred at $x$. The local degree at an isolated zero of a map
$F\colon\R^m\to\R^m$ defined near zero is the degree of $F/|F|$
on a sufficiently small sphere about zero. We use its homotopy
invariance and product formula \cite[Lemmas~2.1.21 and~2.1.22,
Section~2.2]{JM}. For a finite fixed point set put
\[
C_n(f)=\#\{x\in\Fix(f^n)\mid\ind(f^n,x)\ne0\}.
\]

\begin{corollary}\label{cor:index}
Let $f\colon S^2\to S^2$ be of class $C^1$ and $D=|\deg f|\ge2$.
Whenever $\Fix(f^n)$ is finite, the progression estimate of Theorem~A
and inequality~\eqref{eq:extra} each hold with $C_n(f)$ in place of
$P_n(f)$, under their respective hypotheses. In particular, if
$n_j\to\infty$ and all $\Fix(f^{n_j})$ are finite, then
\[
\liminf_{j\to\infty}\frac{C_{n_j}(f)}{D^{n_j}}\ge\frac18 .
\]
\end{corollary}

\begin{proof}
A fixed point of index zero gives an unlink. Its signature is zero
and its nullity is one. The nullity term in~\eqref{eq:nullity}
therefore allows us to omit this point from the count.

\medskip
\noindent\emph{The local degree in two coordinate systems.}
Let $p$ be an isolated fixed point of $v\circ u$. Work with the
original $C^1$ graphs in~\eqref{eq:st}. Use oriented coordinates
centred at $p$ and $u(p)$ in the two factors. The local
intersection number is the local degree of the difference of the
two parametrizations, up to a sign accounting for the orientations.
Negating the second block of two coordinates preserves orientation,
so we can use
\[
(z,w)\longmapsto(z-v(w),w-u(z)).
\]
The change of variables $(z,w)\mapsto(z,\xi)$, where
$\xi=w-u(z)$, is orientation preserving. In these variables use
the homotopy
\[
(z,\xi)\longmapsto (z-v(u(z)+\tau\xi),\xi),
\qquad 0\le \tau\le1 .
\]
Every zero has $\xi=0$ and $z=v(u(z))$. Hence the origin is
the only zero in a common small neighbourhood throughout the homotopy.
At $\tau=0$ the map is the product of $\id-v\circ u$ and the
identity. Its degree is $\ind(v\circ u,p)$.

Now use the common linear projection of Lemma~\ref{lem:link}.
Up to changes of orientation the difference map is
\[
(z,z')\longmapsto(z-z',b_1(z)-b_2(z')).
\]
Put $z'=z+\xi$ and replace $b_2(z+\xi)$ by $b_2(z+\tau\xi)$.
Again every zero has $\xi=0$. At $\tau=0$ the second block is
$b_1(z)-b_2(z)$, whose local degree is the winding number of this
difference on the base circle. Multiplication by $-1$ leaves the
winding unchanged, as does the subsequent smooth approximation
in Lemma~\ref{lem:link}. We conclude that
\[
|\ind(v\circ u,p)|=|\ell|.
\]

\medskip
\noindent\emph{Removing the contacts of index zero.}
Let $c_0$ be the number of such contacts between the two graphs.
At each of them $\ell=0$, so the link is an unlink. An untwisted
annulus has Seifert matrix $(0)$. The corresponding signature
vanishes and the nullity is one for both characters. It follows
that $N_t\ge c_0$, so~\eqref{eq:nullity} gives
\[
|A_t|\le c-c_0,\qquad t=x,2x.
\]
The $c_0$ links also contribute zero to the sum of signature
differences. The last estimate of Proposition~\ref{prop:square}
therefore becomes
\[
4x^2|Q|\le 2|A_x|+|A_{2x}|+(c-c_0)\le4(c-c_0).
\]
For the two graphs alone $c-c_0=C_n(f)$. With the additional
spheres it is $C_n(f)+r(1+b_k)$. Substituting these counts proves
both finite-time estimates. Taking the same two limits as in
Theorem~\ref{th:all}, now along $n_j$, proves the last assertion.
\end{proof}

\section*{Acknowledgments}
I am grateful to my advisor, Professor Grzegorz Graff, for his valuable
comments and~suggestions.

\subsection*{Formalization}
The accompanying Lean~4 code derives Theorem~A from a specialized
form of Gilmer's configuration theorem. This input, including
the identification of the local signatures, is an explicit hypothesis.
The formalization does not cover Section~\ref{sec:all}.

\subsection*{AI Declaration}
The author declares that artificial intelligence tools were used in
the creation of this article. They assisted in developing and checking
the proofs, in drafting the manuscript and in writing the Lean code.

\end{document}